\documentclass[runningheads]{llncs}
\usepackage{algorithm}
\usepackage{algorithmic}
\usepackage{subcaption}
\usepackage{float}
\usepackage{graphicx}
\usepackage{xcolor}
\usepackage{hyperref}       
\usepackage{url}
\usepackage{ dsfont }

\usepackage{amsmath, amssymb}
\begin{document}
\title{Absence of Probability Gaps for Non-Square-Free Power Equations in Finite Groups}
\titlerunning{Non-Square-Free Power Equations in Finite Groups}
%
\author{Vladimir Yankovskiy\orcidID{0000-0002-6013-6319}}
\institute{\email{vladimir.vank0vskiy@yandex.com}}
\authorrunning{V. Yankovskiy}

%
%
\maketitle              
\begin{abstract}
In this paper, we prove that for any positive integer $n$ that is not square-free the fraction of elements $g$ such that $g^n = 1$ in finite nilpotent groups of bounded derived length whose exponent does not divide $n$ can be arbitrarily close to $1$. Moreover, for any prime power $p^k$ with $k \geq 2$ we explicitly construct an infinite series of example groups $G_{p, k, r}$ with exponent $p^{k+1}$, bounded derived length and the fraction of elements whose order does not divide $p^k$ being $\Theta_{p, k}(\frac{1}{\log |G_{p, k, r}|})$

\end{abstract}
\section{Introduction}

\begin{definition}
For a finite group $G$ and a positive integer $n$, define
\[
 P_n(G)=\frac{|\{g\in G:g^n=1\}|}{|G|}\]
 \[c_n=\sup_{\substack{G\text{ finite}\\exp(G)\nmid n}}P_n(G)\] \[c_n^{nil} = \sup_{\substack{G\text{ finite nilpotent}\\exp(G)\nmid n}}P_n(G)
\]
For a group $G$, define its derived series by
\[
G^{(0)}=G,
\qquad
G^{(i+1)}=[G^{(i)},G^{(i)}].
\]
The derived length of a soluble group $G$ is
\[
\operatorname{dl}(G)
=
\min\{d\geq 0:G^{(d)}=1\}.
\]
For a positive integer $n$ and an integer $d\geq 1$,
define
\[
c_{n,d}^{\mathrm{sol}}
=
\sup_{\substack{
G\text{ finite soluble}\\
\operatorname{dl}(G)\leq d\\
\exp(G)\nmid n
}}
P_n(G).
\]
\end{definition}

It is known that $c_2 = \frac{3}{4}$ (\cite{Miller}) and $c_3 = \frac{7}{9}$ (\cite{Laffey3,LaffeyP}). But what happens when $n > 3$?

Several partial results are also known for larger $n$: in particular, in \cite{LaffeyP} it is proved that for any prime $p$ we have \[\sup_{G\text{ finite non-p-group}} P_p(G) \leq \frac{p}{p+1}
\] 
and in \cite{Laffey4} it is proved that \[\sup_{G\text{ finite non-2-group}} P_4(G) \leq \frac{8}{9}
\] 

Also, it is proved in \cite{Khukhro}, that $c_5 \geq \frac{24}{25}$

Amir, Blachar, Gerasimova and Kozma \cite{ABGKProbLaws}
raised the question of whether every group law admits
a probability gap over finite groups.

For power laws, Mann and Martinez
\cite{MannMartinez} established the existence
of a probability gap within the class of finite groups
with a bounded number of generators.
More precisely, for every pair of positive integers
$n$ and $m$, there exists $\varepsilon(n,m)>0$
such that
\[
    \sup_{\substack{
        G\text{ finite}\\
        d(G)\leq m\\
        \exp(G)\nmid n
    }}
    P_n(G)
    \leq 1-\varepsilon(n,m),
\]
where $d(G)$ denotes the minimum number of generators
of $G$.

In contrast, we show that a bound on the derived length
does not necessarily ensure the existence of a
probability gap, even within the class of finite
nilpotent groups.

If $n$ is divisible by the square of a prime we get the following result:

\begin{theorem}
\label{thm:main}
Let $n$ be a positive integer that is not square-free.
For every prime divisor $p$ of $n$ such that
$k=v_p(n)\geq 2$, put
\[
    d_{p,k}=\lceil\log_2(p+1)\rceil+k-1.
\]
Then
\[
    \sup_{\substack{
        G\text{ finite }p\text{-group}\\
        \exp(G)=p^{k+1}\\
        \operatorname{dl}(G)\leq d_{p,k}
    }}
    P_n(G)=1.
\]

In particular, putting
\[
    d(n)=
    \min_{\substack{
        p\text{ prime}\\
        v_p(n)\geq 2
    }}
    \left(
        \lceil\log_2(p+1)\rceil+v_p(n)-1
    \right),
\]
we have
\[
    \sup_{\substack{
        G\text{ finite nilpotent}\\
        \operatorname{dl}(G)\leq d(n)\\
        \exp(G)\nmid n
    }}
    P_n(G)=1.
\]
Consequently,
\[
    c_n=c_n^{\mathrm{nil}}
       =c_{n,d(n)}^{\mathrm{sol}}=1.
\]
\end{theorem}

\begin{corollary}\label{cor:nonnil}
Suppose $n$ is a non-square-free number, which is not a prime power.
Then 
\[
sup_{\substack{
G\text{ finite non-nilpotent}\\
\exp(G)\nmid n
}}
P_n(G) = 1
\]
\end{corollary}

Corollary ~\ref{cor:nonnil} is especially interresting as it contrasts the existence of a gap for finite non-nilpotent groups (actually, non-2-groups - an even stronger statement) for $n=4$ (\cite{Laffey4}).

Actually, a stronger result holds for prime powers $n = p^k$:

\begin{theorem}\label{thm:prime-powers}
    For every prime $p$, $k \geq 2$, $r \geq 0$ there exists a group $G_{p, k, r}$, such that
    \[exp(G_{p, k, r}) = p^{k+1}\]
    \[|G_{p, k, r}| = p^{(p^2-1)p^{r+k-2}+(r+2)p^{k-2}+\frac{p^{k-2}-1}{p-1}}\]
    \[P_{p^k}(G_{p,k,r})=1-\frac{(p-1)^k}{p^{r+k}}\]
    \[dl(G_{p,k,r}) \leq \left\lceil\log_2(p+1)\right\rceil+k-1\]
\end{theorem}

\begin{corollary}\label{cor:asympt}
For every fixed prime $p$ and integer $k\geq 2$,
\[
\lim_{r\to\infty}
\left(1-P_{p^k}(G_{p,k,r})\right)
\log |G_{p,k,r}|
=
\frac{(p-1)^k(p^2-1)\log p}{p^2}.
\]
In particular, as $r\to\infty$,
\[
1-P_{p^k}(G_{p,k,r})
\sim
\frac{(p-1)^k(p^2-1)\log p}
     {p^2\log |G_{p,k,r}|},
\]
and hence
\[
1-P_{p^k}(G_{p,k,r})
=
\Theta_{p,k}\left(
\frac{1}{\log |G_{p,k,r}|}
\right).
\]
\end{corollary}

Note that these results do not contradict the result of \cite{Laffey4} as all those examples are $p$-groups.

We now construct the required family of counterexamples.

\section{Basic groups $B_p$}

\begin{definition}\label{def:algebra}
Let $p$ be a prime. Consider the oriented cycle with vertex set $\mathbb{F}_p$ and one arrow from $i$ to $i+1$ for each $i\in\mathbb{F}_p$. Let $J_p$ be the $\mathbb{F}_p$-algebra with basis
\[
 \{e_{i,d}:i\in\mathbb{F}_p,\ 1\le d\le p\},
\]
where $e_{i,d}$ represents the path of length $d$ starting at $i$. Multiplication is defined by
\[
 e_{i,d}e_{j,s}=\begin{cases}
 e_{i,d+s},&j=i+d\text{ in }\mathbb{F}_p,\ d+s\le p,\\
 0,&\text{otherwise}.
 \end{cases}
\]

Define $B_p=1+J_p$ with multiplication $(1+u)(1+v)=1+u+v+uv$.
\end{definition}

\begin{proposition}
$B_p$ is a group of order $p^{p^2}$
\end{proposition}
\begin{proof}
The algebra $J_p$ is the positive-length path algebra of the oriented cycle modulo the ideal generated by paths of length $p+1$. Hence it is associative, has dimension $p^2$, and satisfies $J^{p+1}=0$. In the unitization of $J_p$, the inverse of $1+u$ is $\sum_{d=0}^p(-u)^d$.
\end{proof}

\begin{lemma}\label{lem:base}
There exist a central element $z \in B_p$ of order $p$, a surjective homomorphism $\ell:B_p\to\mathbb{F}_p^p$, and an automorphism $\sigma$ of order $p$ such that
\[
 b^p=z^{Q(\ell(b))},\qquad \sigma(z)=z,\qquad
 \ell(\sigma(b))=S\ell(b),
\]
where $Q(a)=\prod_{i\in\mathbb{F}_p}a_i$ and $S$ is the cyclic coordinate shift $(Sa)_i=a_{i-1}$.
\end{lemma}
\begin{proof}
Write $u=\sum_i a_i e_{i,1}+u_{\ge2}$, where $u_{\ge2}$ is a linear combination of paths of length at least two. Since the characteristic is $p$ and $1$ commutes with $u$,
\[
 (1+u)^p=1+u^p
 =1+\left(\sum_i a_i e_{i,1}\right)^p.
\]
Indeed, any term involving $u_{\ge2}$ has length at least $p+1$ and vanishes. Each nonzero product of $p$ arrows traverses the entire cycle once. Consequently,
\[
 u^p=\left(\prod_i a_i\right)c,
 \qquad c=\sum_i e_{i,p}.
\]
The element $c$ is nonzero and satisfies $cJ_p=J_pc=0$. Therefore $z=1+c$ is central of order $p$, and $z^t=1+tc$ for $t\in\mathbb{F}_p$, where exponents are interpreted modulo $p$.

Define $\ell(1+u)=(a_i)_i$. This is a surjective homomorphism to the additive group $\mathbb{F}_p^p$, since products in $J_p$ have no length-one component. The displayed power formula gives $b^p=z^{Q(\ell(b))}$.

The map $e_{i,d}\mapsto e_{i+1,d}$ preserves multiplication and induces an automorphism $\sigma$ of $B_p$. Its order is exactly $p$, as witnessed by its action on the length-one basis. It fixes $c$ and hence $z$, and induces $S$ on $\mathbb{F}_p^p$. Finally, $Q(Sa)=Q(a)$ for every $a\in\mathbb{F}_p^p$.
\end{proof}

\begin{corollary}
$exp(B_p) = p^2$
\end{corollary}
\begin{proof}
It follows from Lemma ~\ref{lem:base} that all elements have order dividing $p^2$, and choosing all $a_i=1$ yields an element whose $p$-th power is $z\ne1$. Thus $exp(B_p)=p^2$.
\end{proof}

\section{Central products $P_{p, r}$}

\begin{definition}
Fix a nonnegative integer $r$. Let $D_{p,r}=\prod_{k\in \mathbb{F}_p^r}B_{p,k}$, where each $B_{p,k}$ is a copy of $B_p$, and let $z_k$ denote the copy of $z$ in the $k$-th factor.

$$M_{p,r}:=\left\{\prod_{k\in \mathbb{F}_p^r}z_k^{t_k}:t_k\in\mathbb{F}_p,\ \sum_{k\in \mathbb{F}_p^r}t_k=0\right\}$$

$$P_{p,r} = D_{p,r} / M_{p, r}$$
\end{definition}

\begin{proposition}\label{prop:central}
$$|P_{p,r}| = p^{(p^2-1)p^r+1}$$
\end{proposition}
\begin{proof}
$$|D_{p,r}|=p^{p^2p^r}$$
$$|M_{p,r}|=p^{p^r-1}$$
\end{proof}

\begin{lemma}\label{lem:central}
The images of all $z_k$ coincide with a central element $z$ of order $p$. There is a surjective homomorphism $L:P_{p,r}\to(\mathbb{F}_p^p)^{\mathbb{F}_p^r}$ such that, writing $L(v)=(u_k)_{k\in \mathbb{F}_p^r}$,
\[
 v^p=z^{\sum_{k\in \mathbb{F}_p^r}Q(u_k)}.
\]
\end{lemma}
\begin{proof}
The subgroup $Z_0=\prod_{k\in \mathbb{F}_p^r}\langle z_k\rangle$ is central in $D_{p,r}$. The map $Z_0\to\mathbb{F}_p$ sending $\prod_k z_k^{t_k}$ to $\sum_k t_k$ is a surjective homomorphism with kernel $M_{p,r}$. Thus the images of all $z_k$ in $P_{p,r}$ coincide and have order $p$.

Since $\ell(z)=0$, the coordinatewise surjective homomorphism $D_{p,r}\to(\mathbb{F}_p^p)^{\mathbb{F}_p^r}$ induced by $\ell$ annihilates $M_{p,r}$ and descends to a surjective homomorphism $L$ on $P_{p,r}$. Applying Lemma~\ref{lem:base} in each factor gives the stated formula for $v^p$.
\end{proof}

\begin{corollary}
$exp(P_{p,r}) = p^2$
\end{corollary}
\begin{proof}
It follows from Lemma ~\ref{lem:central} that $exp(P_{p,r})\mid p^2$, and surjectivity of $L$ allows us to choose one coordinate vector with all entries equal to one and all other coordinate vectors zero. The corresponding $p$-th power is $z\ne1$, proving equality.
\end{proof}

\section{Semidirect product $G_{p, r}$}

\begin{definition}\label{def:action}

Let $E_{p,r}=\mathbb{F}_p^r\times\mathbb{F}_p$. For $h=(a,j)\in E_{p,r}$ and $b=(b_k)_{k\in \mathbb{F}_p^r}\in D_{p, r}$, define
\[
 (h\cdot b)_k=\sigma^j(b_{k-a}).
\]
\end{definition}

\begin{proposition}\label{prop:action}
The action in Definition~\ref{def:action} induces an action of $E_{p,r}$ on $P_{p,r}$ by automorphisms fixing $z$. The semidirect product
\[
 G_{p,r}=P_{p,r}\rtimes E_{p,r}
\]
is a finite $p$-group of order $p^{(p^2-1)p^r+r+2}$.
\end{proposition}
\begin{proof}
Each map is an automorphism of $D_{p, r}$, being a permutation of factors followed by coordinatewise automorphisms. For $h=(a,j)$ and $h'=(a',j')$,
\[
 (h\cdot(h'\cdot b))_k=\sigma^{j+j'}(b_{k-a-a'})=((h+h')\cdot b)_k.
\]
The identity acts trivially. Since $\sigma$ fixes $z$, the action permutes the generators $z_k$ of $Z_0$ and preserves the sum of their exponents. It therefore preserves $M_{p,r}$ and fixes the common image $z$ in $P_{p,r}$. The order formula follows from Proposition~\ref{prop:central} and $|E_{p,r}|=p^{r+1}$.
\end{proof}

\section{Classification of $p^2$-th powers in $G_{p, r}$}

\begin{proposition}\label{prop:power}
For $v\in P_{p,r}$, write $L(v)=(u_k)_{k\in \mathbb{F}_p^r}$ and define
\[
 \Lambda(v)=\sum_{k\in \mathbb{F}_p^r}\sum_{i\in\mathbb{F}_p}u_{k,i}.
\]
Then $\Lambda:P_{p,r}\to\mathbb{F}_p$ is a surjective homomorphism, and for every $g=(v,(a,j))\in G_{p,r}$,
\[
 g^{p^2}=\begin{cases}
 1,&a\ne0,\\
 1,&a=0,\ j=0,\\
 z^{\Lambda(v)},&a=0,\ j\ne0.
 \end{cases}
\]
Here $z$ is identified with its image in $G_{p,r}$.
\end{proposition}
\begin{proof}
Surjectivity of $\Lambda$ follows from that of $L$ and the fact that summation of all coordinates is a nonzero linear functional. Put $h=(a,j)$. Since $ph=0$ in $E_{p,r}$, the semidirect product multiplication gives
\[
 g^p=v\,h(v)\cdots h^{p-1}(v)\in P_{p,r}.
\]
By equivariance of $\ell$ and the definition of the action, the $k$-th coordinate of $L(g^p)$ is
\[
 w_k=\sum_{t=0}^{p-1}S^{jt}u_{k-ta}.
\]
Lemma~\ref{lem:central} therefore yields
\begin{equation}\label{eq:power}
 g^{p^2}=z^{\sum_{k\in \mathbb{F}_p^r}Q(w_k)}.
\end{equation}

Suppose first that $a\ne0$. Reindexing the sum modulo $p$ gives
\[
 w_{k+a}=\sum_{t=0}^{p-1}S^{jt}u_{k+a-ta}=S^jw_k.
\]
Since $Q$ is invariant under $S$, the value $Q(w_k)$ is constant on each orbit of translation by $a$. Every such orbit has length $p$. Its contribution to the exponent in \eqref{eq:power} is consequently zero in $\mathbb{F}_p$. Thus $g^{p^2}=1$.

If $a=j=0$, then $g\in P_{p,r}$ and $g^{p^2}=1$ by Lemma~\ref{lem:central}.

Finally, suppose that $a=0$ and $j\ne0$. Multiplication by $j$ permutes $\mathbb{F}_p$, so
\[
 w_k=\sum_{t=0}^{p-1}S^tu_k=(s_k,\ldots,s_k),
 \qquad s_k=\sum_{i\in\mathbb{F}_p}u_{k,i}.
\]
It follows that $Q(w_k)=s_k^p=s_k$. Substitution into \eqref{eq:power} gives $g^{p^2}=z^{\Lambda(v)}$, as required.
\end{proof}

\section{Probability of $g^{p^2} = 1$ in $G_{p, r}$}

\begin{lemma}\label{lem:squares}
$$P_{p^2}(G_{p,r})=1-\frac{(p-1)^2}{p^{r+2}}$$
\end{lemma}
\begin{proof}
A uniformly distributed element $g=(v,(a,j))$ has independent uniform coordinates $v\in P_{p,r}$, $a\in \mathbb{F}_p^r$, and $j\in\mathbb{F}_p$. By Proposition~\ref{prop:power}, its $p^2$-th power is nontrivial if and only if $a=0$, $j\ne0$, and $\Lambda(v)\ne0$. Since $\Lambda$ is surjective, its fibers have equal cardinality. Consequently,
\[
 P(g^{p^2}\ne1)=p^{-r}\frac{p-1}{p}\frac{p-1}{p}
 =\frac{(p-1)^2}{p^{r+2}}.
\]
\end{proof}

\begin{proposition}\label{prop:squares}
$$exp(G_{p, r}) = p^3$$
\end{proposition}
\begin{proof}
Every $p^2$-th power belongs to $\langle z\rangle$, so every element has order dividing $p^3$. By Lemma ~\ref{lem:squares} $P_{p^2}(G_{p,r}) < 1$ and that implies the existence of an element of order $p^3$. Hence $exp(G_{p,r})=p^3$.
\end{proof}

This proves Theorem ~\ref{thm:main} for $n = p^2$, as $exp(G_{p, r}) = p^3$ and $P_{p^2}(G_{p, r}) = 1 - \frac{(p - 1)^2}{p^{r+2}} \to_{r \to \infty} 1$

\section{Extension to Higher Prime Powers via Wreath Products}

\begin{definition}\label{def:wreath}
For a finite group $H$ and a prime $p$, let $H\wr C_p$ denote the regular wreath product $H^p\rtimes C_p$, where the cyclic group $C_p=\langle a\rangle$ acts on the $p$ factors of $H^p$ by cyclic permutation.
\end{definition}

\begin{lemma}\label{lem:wreath-probability}
For every finite group $H$, every prime $p$, and every positive integer $m$,
\[
 P_{pm}(H\wr C_p)=\frac1p P_{pm}(H)^p+\frac{p-1}{p}P_m(H).
\]
\end{lemma}

\begin{proof}
Write $W=H\wr C_p$. A uniformly distributed element of $W$ has the form $g=(h_1,\ldots,h_p;a^j)$, where the coordinates $h_i$ are independent and uniform in $H$, and $j$ is independent and uniform modulo $p$.

If $j=0$, then $g^{pm}=1$ if and only if $h_i^{pm}=1$ for every $i$. The conditional probability is therefore $P_{pm}(H)^p$.

If $j\ne0$, the permutation induced by $a^j$ is a single cycle of length $p$. The coordinates of $g^p$ are cyclic rotations of a product of all the $h_i$, taken in the order determined by this cycle. Such rotations are conjugate in $H$: for any $x,y\in H$, the products $xy$ and $yx$ are conjugate. Hence $g^{pm}=1$ if and only if one of these coordinate products has trivial $m$-th power. The product of independent uniform elements of a finite group is uniform, since, after fixing all but one factor, multiplication is a bijection in the remaining factor. Thus the conditional probability is $P_m(H)$.

Weighting the two conditional probabilities by $1/p$ and $(p-1)/p$, respectively, gives the claimed identity.
\end{proof}

\begin{lemma}\label{lem:wreath-exponent}
If $H$ is a finite $p$-group of exponent $p^s$, where $s\ge0$, then
\[
 exp(H\wr C_p)=p^{s+1}.
\]
\end{lemma}
\begin{proof}
The quotient of $H\wr C_p$ by its base group $H^p$ has exponent $p$. Hence the $p$-th power of every element lies in $H^p$, whose exponent is $p^s$. It follows that $exp(H\wr C_p)$ divides $p^{s+1}$.

Since $H$ is a finite $p$-group, it contains an element $h$ of order $p^s$. The element $g=(h,1,\ldots,1;a)$ satisfies $g^p=(h,\ldots,h;1)$. If $s\ge1$, this power has order $p^s$, so $g$ has order $p^{s+1}$. If $s=0$, then $H$ is trivial and $g=a$ has order $p$. This proves the equality.
\end{proof}

\begin{definition}\label{def:iterated-wreath}
For a prime $p$ and a nonnegative integer $r$, define recursively
\[
 G_{p,2,r}=G_{p,r},\qquad
 G_{p,k+1,r}=G_{p,k,r}\wr C_p\quad(k\ge2),
\]
where $G_{p,r}$ is the group constructed in Proposition~\ref{prop:action}.
\end{definition}

\begin{proposition}\label{prop:iterated-wreath-order}
For every prime $p$, every integer $k\ge2$, and every nonnegative integer $r$,
the group $G_{p,k,r}$ of Definition~\ref{def:iterated-wreath} has order
\[
 |G_{p,k,r}|=
 p^{(p^2-1)p^{r+k-2}+(r+2)p^{k-2}+\frac{p^{k-2}-1}{p-1}}.
\]
\end{proposition}
\begin{proof}
By Proposition~\ref{prop:action}, the initial group satisfies
\[
 |G_{p,2,r}|=|G_{p,r}|=p^{(p^2-1)p^r+r+2}.
\]
For every finite group $U$, the regular wreath product $U\wr C_p$
has order $p|U|^p$. Hence the recursive construction yields
\[
 |G_{p,k+1,r}|=p|G_{p,k,r}|^p.
\]
Writing $a_k=\log_p|G_{p,k,r}|$, we have
$a_2=(p^2-1)p^r+r+2$ and $a_{k+1}=pa_k+1$. Solving this recurrence gives 
\[
 a_k=p^{k-2}a_2+\sum_{j=0}^{k-3}p^j
 =p^{k-2}a_2+\frac{p^{k-2}-1}{p-1},
\]
where the sum is empty when $k=2$. Substituting $a_2$ and exponentiating
proves the formula.
\end{proof}

\begin{lemma}\label{lem:prime-powers}
For every prime $p$, every integer $k\ge2$, and every nonnegative integer $r$, the finite $p$-group $G_{p,k,r}$ satisfies
\[
 exp(G_{p,k,r})=p^{k+1}\]
 \[ \]
 \[P_{p^k}(G_{p,k,r})=1-\frac{(p-1)^k}{p^{r+k}}.
\]
\end{lemma}
\begin{proof}
The case $k=2$ follows from Lemma~\ref{lem:squares} and Proposition~\ref{prop:squares}. Suppose that the assertion holds for some $k\ge2$ and put $H=G_{p,k,r}$. By Lemma~\ref{lem:wreath-exponent},
\[
 exp(G_{p,k+1,r})=p^{k+2}.
\]
Since $exp(H)=p^{k+1}$, we have $P_{p^{k+1}}(H)=1$. Applying Lemma~\ref{lem:wreath-probability} with $m=p^k$ gives
\begin{align*}
 P_{p^{k+1}}(G_{p,k+1,r})
 &=\frac1p+\frac{p-1}{p}P_{p^k}(H)\\
 &=\frac1p+\frac{p-1}{p}\left(1-\frac{(p-1)^k}{p^{r+k}}\right)\\
 &=1-\frac{(p-1)^{k+1}}{p^{r+k+1}}.
\end{align*}
This completes the induction. For fixed $p$ and $k$, letting $r\to\infty$ yields $P_{p^k}(G_{p,k,r})\to1$, whereas $exp(G_{p,k,r})\nmid p^k$ for every $r$. Hence $c_{p^k}=1$.
\end{proof}

This proves Theorem ~\ref{thm:prime-powers} (from Lemma ~\ref{lem:prime-powers} and Proposition ~\ref{prop:iterated-wreath-order}), except for the derived length bound, and Theorem ~\ref{thm:main} for $n = p^k$.

\section{Estimation of the derived length of $G_{p, k, r}$}

\begin{lemma}\label{lem:alg}
Let $J$ be a nilpotent associative algebra over a field.
Suppose that $J^m=0$ for some integer $m\geq 2$.
Then the algebra group $1+J$ satisfies
\[
(1+J)^{(d)}\subseteq 1+J^{2^d}
\]
for every integer $d\geq 0$.
In particular,
\[
\operatorname{dl}(1+J)
\leq \left\lceil\log_2 m\right\rceil.
\]
\end{lemma}

\begin{proof}
First, we show that for all positive integers $a,b$,
\[
[1+J^a,1+J^b]\subseteq 1+J^{a+b}.
\]

Let $x\in J^a$ and $y\in J^b$.
Since
\[
xy,yx\in J^{a+b},
\]
the images of $1+x$ and $1+y$ commute in the
algebra group $1+(J/J^{a+b})$.

The natural homomorphism
\[
1+J\longrightarrow 1+(J/J^{a+b})
\]
has kernel $1+J^{a+b}$. Consequently,
\[
[1+x,1+y]\in 1+J^{a+b},
\]
which proves the required inclusion.

We now proceed by induction on $d$.
For $d=0$, the assertion is immediate.
Suppose that
\[
(1+J)^{(d)}\subseteq 1+J^{2^d}.
\]
Then
\begin{align*}
(1+J)^{(d+1)}
&=[(1+J)^{(d)},(1+J)^{(d)}]\\
&\subseteq [1+J^{2^d},1+J^{2^d}]\\
&\subseteq 1+J^{2^{d+1}}.
\end{align*}
This completes the induction.

Taking $d=\lceil\log_2 m\rceil$, we obtain
$2^d\geq m$. Since $J^m=0$, it follows that
\[
(1+J)^{(d)}
\subseteq 1+J^{2^d}
=1.
\]
Hence
\[
\operatorname{dl}(1+J)
\leq \left\lceil\log_2 m\right\rceil.
\]
\end{proof}

\begin{proposition}
For every prime $p$, every integer $k\geq 2$,
and every nonnegative integer $r$, the group
$G_{p,k,r}$ satisfies
\[
\operatorname{dl}(G_{p,k,r})
\leq
\left\lceil\log_2(p+1)\right\rceil+k-1.
\]
In particular, for fixed $p$ and $k$, the derived
lengths of the groups $G_{p,k,r}$ are uniformly
bounded independently of $r$.
\end{proposition}

\begin{proof}
Recall that the algebra $J_p$ introduced in
Definition~\ref{def:algebra} satisfies
\[
J_p^{p+1}=0.
\]
Applying Lemma~\ref{lem:alg} to the algebra group
$B_p=1+J_p$, we obtain
\[
\operatorname{dl}(B_p)
\leq
\left\lceil\log_2(p+1)\right\rceil.
\]

Since
\[
D_{p,r}=\prod_{u\in\mathbb F_p^r}B_{p,u}
\]
is a direct product of copies of $B_p$, we have
\[
\operatorname{dl}(D_{p,r})
=
\operatorname{dl}(B_p).
\]
Moreover, derived length does not increase under
taking quotients. Therefore, since
\[
P_{p,r}=D_{p,r}/M_{p,r},
\]
we obtain
\[
\operatorname{dl}(P_{p,r})
\leq
\left\lceil\log_2(p+1)\right\rceil.
\]

Recall that
\[
G_{p,2,r}=G_{p,r}
=P_{p,r}\rtimes E_{p,r},
\]
where $E_{p,r}$ is abelian.
It follows that
\[
G_{p,2,r}^{(1)}\subseteq P_{p,r}.
\]
Consequently,
\[
\operatorname{dl}(G_{p,2,r})
\leq
\operatorname{dl}(P_{p,r})+1
\leq
\left\lceil\log_2(p+1)\right\rceil+1.
\]

Now let $H$ be a soluble group and consider the
regular wreath product
\[
W=H\wr C_p=H^p\rtimes C_p.
\]
Since $W/H^p\cong C_p$ is abelian,
\[
W^{(1)}\subseteq H^p.
\]
Hence
\[
\operatorname{dl}(W)
\leq
\operatorname{dl}(H^p)+1
=
\operatorname{dl}(H)+1.
\]

By Definition~\ref{def:iterated-wreath},
\[
G_{p,k+1,r}=G_{p,k,r}\wr C_p.
\]
Thus
\[
\operatorname{dl}(G_{p,k+1,r})
\leq
\operatorname{dl}(G_{p,k,r})+1.
\]

Induction on $k$, starting with the bound for
$G_{p,2,r}$, yields
\begin{align*}
\operatorname{dl}(G_{p,k,r})
&\leq
\operatorname{dl}(G_{p,2,r})+k-2\\
&\leq
\left\lceil\log_2(p+1)\right\rceil+k-1.
\end{align*}
\end{proof}

\section{General proof of Theorem ~\ref{thm:main}}

Let $n$ be a positive integer that is not square-free.
Fix a prime divisor $p$ of $n$ such that
$k=v_p(n)\geq 2$, and write
\[
    n=p^k s,
    \qquad \gcd(p,s)=1.
\]

Consider the family of finite $p$-groups
$G_{p,k,r}$ constructed in Definition~\ref{def:iterated-wreath}.
By Theorem~\ref{thm:prime-powers}, for every nonnegative integer $r$,
\[
    \exp(G_{p,k,r})=p^{k+1},
\]
\[
    P_{p^k}(G_{p,k,r})
    =1-\frac{(p-1)^k}{p^{r+k}},
\]
and
\[
    \operatorname{dl}(G_{p,k,r})
    \leq \lceil\log_2(p+1)\rceil+k-1
    =d_{p,k}.
\]

Since $G_{p,k,r}$ is a finite $p$-group,
the order of each of its elements is a power of $p$.
As $\gcd(p,s)=1$, for every $g\in G_{p,k,r}$,
\[
    g^n=1
    \iff |g|\mid p^k s
    \iff |g|\mid p^k
    \iff g^{p^k}=1.
\]
Consequently,
\[
    P_n(G_{p,k,r})
    =P_{p^k}(G_{p,k,r})
    =1-\frac{(p-1)^k}{p^{r+k}}.
\]

Moreover, since $k=v_p(n)$,
\[
    \exp(G_{p,k,r})=p^{k+1}\nmid n.
\]

Letting $r\to\infty$, while keeping $p$ and $k$ fixed,
we obtain
\[
    \lim_{r\to\infty}P_n(G_{p,k,r})=1.
\]
Since the derived lengths of these groups are bounded
above by $d_{p,k}$ independently of $r$, it follows that
\[
    \sup_{\substack{
        G\text{ finite }p\text{-group}\\
        \exp(G)=p^{k+1}\\
        \operatorname{dl}(G)\leq d_{p,k}
    }}
    P_n(G)=1.
\]

Now put
\[
    d(n)=
    \min_{\substack{
        q\text{ prime}\\
        v_q(n)\geq 2
    }}
    \left(
        \lceil\log_2(q+1)\rceil+v_q(n)-1
    \right).
\]
Since $n$ is not square-free, the minimum is taken
over a nonempty finite set.

Choose a prime $p_0$ attaining this minimum and put
$k_0=v_{p_0}(n)$.
The groups $G_{p_0,k_0,r}$ are finite nilpotent groups
satisfying
\[
    \operatorname{dl}(G_{p_0,k_0,r})\leq d(n),
    \qquad
    \exp(G_{p_0,k_0,r})\nmid n,
\]
and
\[
    \lim_{r\to\infty}P_n(G_{p_0,k_0,r})=1.
\]
Therefore,
\[
    \sup_{\substack{
        G\text{ finite nilpotent}\\
        \operatorname{dl}(G)\leq d(n)\\
        \exp(G)\nmid n
    }}
    P_n(G)=1.
\]

Every finite nilpotent group is soluble.
Hence, by the definitions of the corresponding
extremal constants,
\[
    1=c_n^{\mathrm{nil}}
      =c_{n,d(n)}^{\mathrm{sol}}
      =c_n.
\]
This completes the proof.

\section{Proof of Corollary ~\ref{cor:nonnil}}

\begin{lemma}\label{lem:nonnil}
Let $n$ be a positive integer. The following conditions are
equivalent:
\begin{enumerate}
    \item There exists a finite non-nilpotent group $G$
    such that $\exp(G)=n$.

    \item The integer $n$ has at least two distinct prime divisors.
\end{enumerate}
\end{lemma}

\begin{proof}

$(1)\Rightarrow(2)$.
Suppose that $n$ has at most one prime divisor.
If $n=1$, then $G$ is trivial and hence nilpotent.
Otherwise, $n=p^a$ for some prime $p$ and some positive
integer $a$.

By Cauchy's theorem, every prime divisor of $|G|$
divides $\exp(G)$. Since $\exp(G)=p^a$, it follows
that $G$ is a finite $p$-group.
Every finite $p$-group is nilpotent, contradicting
the assumption that $G$ is non-nilpotent.

$(2)\Rightarrow(1)$.
Let $p$ and $q$ be two distinct prime divisors of $n$.
Set
\[
    d=\operatorname{ord}_q(p),
\]
where $\operatorname{ord}_q(p)$ denotes the multiplicative
order of $p$ modulo $q$.

Since
\[
    q\mid p^d-1,
\]
the multiplicative group $\mathbb{F}_{p^d}^{\times}$
contains an element $\lambda$ of order $q$.

Let
\[
    V=(\mathbb{F}_{p^d},+)
\]
and let $C_q=\langle t\rangle$ act on $V$ by
\[
    tvt^{-1}=\lambda v
    \qquad (v\in V).
\]
Consider the semidirect product
\[
    H=V\rtimes C_q.
\]

Moreover, $H$ is non-nilpotent.
Indeed, if $H$ were nilpotent, its Sylow $p$-subgroup
$V$ and its Sylow $q$-subgroup $C_q$ would centralize
each other. This contradicts the fact that the action
of $C_q$ on $V$ is nontrivial.

We now show that
\[
    \exp(H)=pq.
\]
Every nonidentity element of $V$ has order $p$.
For any $v\in V$ and any $i\in\{1,\ldots,q-1\}$,
we have
\[
    (vt^i)^q
    =
    \left(
        \sum_{j=0}^{q-1}\lambda^{ij}v
    \right)t^{iq}.
\]
Since $\lambda^i\neq 1$ and $\lambda^{iq}=1$, we obtain
\[
    \sum_{j=0}^{q-1}\lambda^{ij}
    =
    \frac{\lambda^{iq}-1}{\lambda^i-1}
    =0.
\]
Consequently,
\[
    (vt^i)^q=1.
\]
As the image of $vt^i$ in $H/V\cong C_q$ has order $q$,
the element $vt^i$ itself has order $q$.

Hence every nonidentity element of $H$ has order either
$p$ or $q$, and both orders occur. Therefore,
\[
    \exp(H)=pq.
\]

Finally, consider the direct product
\[
    G=H\times C_n.
\]
The group $G$ is metabelian and non-nilpotent, and
\[
    \exp(G)
    =
    \operatorname{lcm}\bigl(\exp(H),\exp(C_n)\bigr)
    =
    \operatorname{lcm}(pq,n)
    =
    n.
\]
This completes the proof.
\end{proof}

Now suppose $n$ is non-squarefree and not a prime power.

Since $n$ is not a prime power, by Lemma ~\ref{lem:nonnil} there exists a finite non-nilpotent
group $H$ such that $\exp(H)\mid n$.

Since $n$ is not square-free, there exists a prime
$p$ such that $k=v_p(n)\geq 2$.
Consider the family of finite $p$-groups $G_{p,k,r}$
constructed in Theorem~2, and put
\[
    K_r=G_{p,k,r}\times H.
\]

Since $H$ is a non-nilpotent quotient of $K_r$,
the group $K_r$ is non-nilpotent for every $r\geq 0$.

Moreover,
\[
    \exp(K_r)
    =\operatorname{lcm}
    \bigl(\exp(G_{p,k,r}),\exp(H)\bigr).
\]
Since
\[
    \exp(G_{p,k,r})=p^{k+1}\nmid n,
\]
we have $\exp(K_r)\nmid n$.

For any two finite groups $A$ and $B$, we have
\[
    P_n(A\times B)=P_n(A)P_n(B),
\]
because $(a,b)^n=1$ if and only if
$a^n=1$ and $b^n=1$.

As $\exp(H)\mid n$, we have $P_n(H)=1$.
Consequently,
\[
    P_n(K_r)
    =P_n(G_{p,k,r})P_n(H)
    =P_n(G_{p,k,r}).
\]
By Theorem~2 and the fact that $v_p(n)=k$,
\[
    P_n(K_r)
    =1-\frac{(p-1)^k}{p^{r+k}}
    \longrightarrow 1
    \qquad\text{as }r\to\infty.
\]

Therefore,
\[
    \sup_{\substack{
        G\text{ finite non-nilpotent}\\
        \exp(G)\nmid n
    }}
    P_n(G)=1.
\]

\section{Proof of Corollary ~\ref{cor:asympt}}

By Theorem ~\ref{thm:prime-powers},
\[
1-P_{p^k}(G_{p,k,r})
=
\frac{(p-1)^k}{p^{r+k}}
\]
and
\[
\log |G_{p,k,r}|
=
\left(
(p^2-1)p^{r+k-2}
+(r+2)p^{k-2}
+\frac{p^{k-2}-1}{p-1}
\right)\log p.
\]
Therefore,
\begin{align*}
&\left(1-P_{p^k}(G_{p,k,r})\right)
\log |G_{p,k,r}|\\
&\quad=
\frac{(p-1)^k(p^2-1)\log p}{p^2}\\
&\qquad+
\frac{(p-1)^k(r+2)\log p}{p^{r+2}}\\
&\qquad+
\frac{(p-1)^{k-1}(p^{k-2}-1)\log p}
     {p^{r+k}}.
\end{align*}
For fixed $p$ and $k$, the last two terms tend to zero
as $r\to\infty$. Consequently,
\[
\lim_{r\to\infty}
\left(1-P_{p^k}(G_{p,k,r})\right)
\log |G_{p,k,r}|
=
\frac{(p-1)^k(p^2-1)\log p}{p^2}.
\]
Since the limit is strictly positive, both asymptotic
statements follow.

\section{Further research}

These results give rise to the following questions:

\subsection{Is $c_n < 1$ for squarefree $n$?}

If the answer is affirmative, then Theorem ~\ref{thm:main} becomes a criterion. 
The problem is that we currently don't know the answers. We only have results of \cite{Miller} for $n=2$ and \cite{Laffey3,LaffeyP} for $n=3$.

\subsection{What are the gaps in the non-nilpotent prime power case?}

It is already known that a gap exists for finite non-nilpotent groups (actually, non-2-groups - an even stronger statement) for $n=4$ (\cite{Laffey4}). 
But how about other prime powers?

\subsection{How small can examples be?}

Namely, what is the minimum possible order of $G_{n,\epsilon}$ if $exp(G_{n,\epsilon}) \nmid n$ and $P_n(G_{n,\epsilon}) > 1 - \epsilon$.

Our family of counterexamples yields the bound $1-P_{p^k}(G_{p,k,r}) = \Theta_{p,k}(\frac{1}{\log(|G_{p,k,r}|)})$ but without any evidence that the bound is tight.

\subsection{What are the gaps for bounded derived length?}

We have shown that for every non-square-free positive
integer $n$, there exists an integer $d$ such that
\[
c_{n,d}^{\mathrm{sol}}=1.
\]
This raises the question of determining the smallest
such integer.

More precisely, for every non-square-free positive
integer $n$, define
\[
d_{\min}(n)
=
\min\{d\geq 1:c_{n,d}^{\mathrm{sol}}=1\}.
\]
Our construction yields the upper bound
\[
d_{\min}(n)
\leq
\min_{\substack{
p\text{ prime}\\
v_p(n)\geq 2
}}
\left(
\left\lceil\log_2(p+1)\right\rceil
+v_p(n)-1
\right).
\]
It remains to determine whether this bound is optimal.

\subsection{What are the gaps for bounded nilpotency class?}

For positive integers $n$ and $c$, define
\[
c_{n,c}^{\mathrm{nil}}
=
\sup_{\substack{
G\text{ finite nilpotent}\\
\operatorname{cl}(G)\leq c\\
\exp(G)\nmid n
}}
P_n(G),
\]
where $\operatorname{cl}(G)$ denotes the nilpotency
class of $G$.

Does there exist a non-square-free positive integer
$n$ and an integer $c$ such that
\[
c_{n,c}^{\mathrm{nil}}=1?
\]
Alternatively, is
\[
c_{n,c}^{\mathrm{nil}}<1
\]
for every fixed pair of positive integers $n,c$?

The bounded-derived-length result does not directly
resolve this question, since bounded derived length
does not imply bounded nilpotency class.

\bibliographystyle{splncs04}
\bibliography{mybibliography}

\end{document}